\documentclass[11pt,a4paper]{article}
\usepackage[T1]{fontenc}
\usepackage[utf8]{inputenc}
\usepackage{lmodern}
\usepackage[a4paper,margin=27mm]{geometry}
\usepackage{amsmath,amssymb,amsthm}
\usepackage{microtype}
\usepackage{enumitem}
\usepackage{graphicx}
\usepackage[dvipsnames]{xcolor}
\usepackage{hyperref}
\hypersetup{colorlinks=true,linkcolor=MidnightBlue,citecolor=MidnightBlue,
  urlcolor=MidnightBlue,pdftitle={The central square of the sandpile identity}}

\setlist{itemsep=3pt,topsep=5pt}
\numberwithin{equation}{section}
\newtheorem{theorem}{Theorem}[section]
\newtheorem{lemma}[theorem]{Lemma}
\newtheorem{proposition}[theorem]{Proposition}
\newtheorem{corollary}[theorem]{Corollary}
\theoremstyle{remark}

\title{On the central square of constant height of the identity sandpile in square boxes with wired boundary conditions}
\author{Robin Kaiser\thanks{%
Department of Mathematics, Technical University of Munich, Germany.
Email: \href{mailto:ro.kaiser@tum.de}{\texttt{ro.kaiser@tum.de}}.
}}
\date{}

\begin{document}
\maketitle
\begin{abstract}
    We consider the abelian sandpile model on a square domain in $\mathbb{Z}^2$ of even side length with wired boundary conditions. We prove that, for all sufficiently large side lengths, the identity configuration contains a concentric square whose side length is at least a fixed positive fraction of that of the original domain and in which every vertex carries exactly two particles. Our proof combines the burning criterion with a discrete-to-continuum rigidity argument.
\end{abstract}



\section{Introduction}

Abelian sandpiles are the flagship model of self-organized criticality, which describes a physical system's tendency to organize itself in a critical state without external fine-tuning of parameters. Orginally introduced in \cite{BTW}, it has be subsequently further analyzed by Dhar \cite{Dhar}, who also coined the term abelian sandpiles, due to the commutative structure of the toppling operations.

Since its inception, abelian sandpiles have seen widespread interest from mathematicians and physicists alike. The model's interesting features stem from the fact that it combines several disciplines of mathematic, such as algebra and the study of the sandpile group \cite{DRSV1995}, analysis and the description of scaling limits \cite{PS2013}, as well as the probabilistic aspects of the model, such as mixing times \cite{JLP2019} and infinite-volume limits \cite{AJ2004}.

In this manuscript, we study the identity configuration on
square domains in $\mathbb{Z}^2$ with wired boundary conditions. Numerical simulations reveal a remarkably intricate geometric
structure, consisting of regular patterns at different scales. A particularly striking feature is the presence of a large
central square in which every vertex carries exactly two
particles.
The main result of this manuscript settles this question
for squares of even side length.

For $m \in \mathbb{N}$, let
\[
    Q_m := \{-m,\ldots,m-1\}^2,
\]
and denote by $e_m$ the identity configuration of the abelian
sandpile on $Q_m$ with wired boundary conditions.

\begin{theorem}\label{thm:main}
There exist constants $c \in (0,1)$ and $m_0 \in \mathbb{N}$
such that, for every $m \geq m_0$,
\[
    e_m(x)=2
    \qquad \text{for all } x \in Q_{\lfloor cm\rfloor}.
\]
\end{theorem}

The main idea of our proof is to represent the identity
configuration as the discrete Laplacian of an integer-valued
potential. By exploiting the burning criterion and the
symmetries of the square domain, we derive a collection of
geometric inequalities for this potential. These inequalities
allow us to show that any departure from the constant-height
pattern forces quadratic growth of a suitably corrected
potential. We then pass to a continuum limit and establish
that such growth is incompatible with the Laplacian bounds
inherited from stability. This yields the existence of a
macroscopic central square of constant height.

\begin{figure}[htbp]
    \centering
    \includegraphics[width=0.32\textwidth]{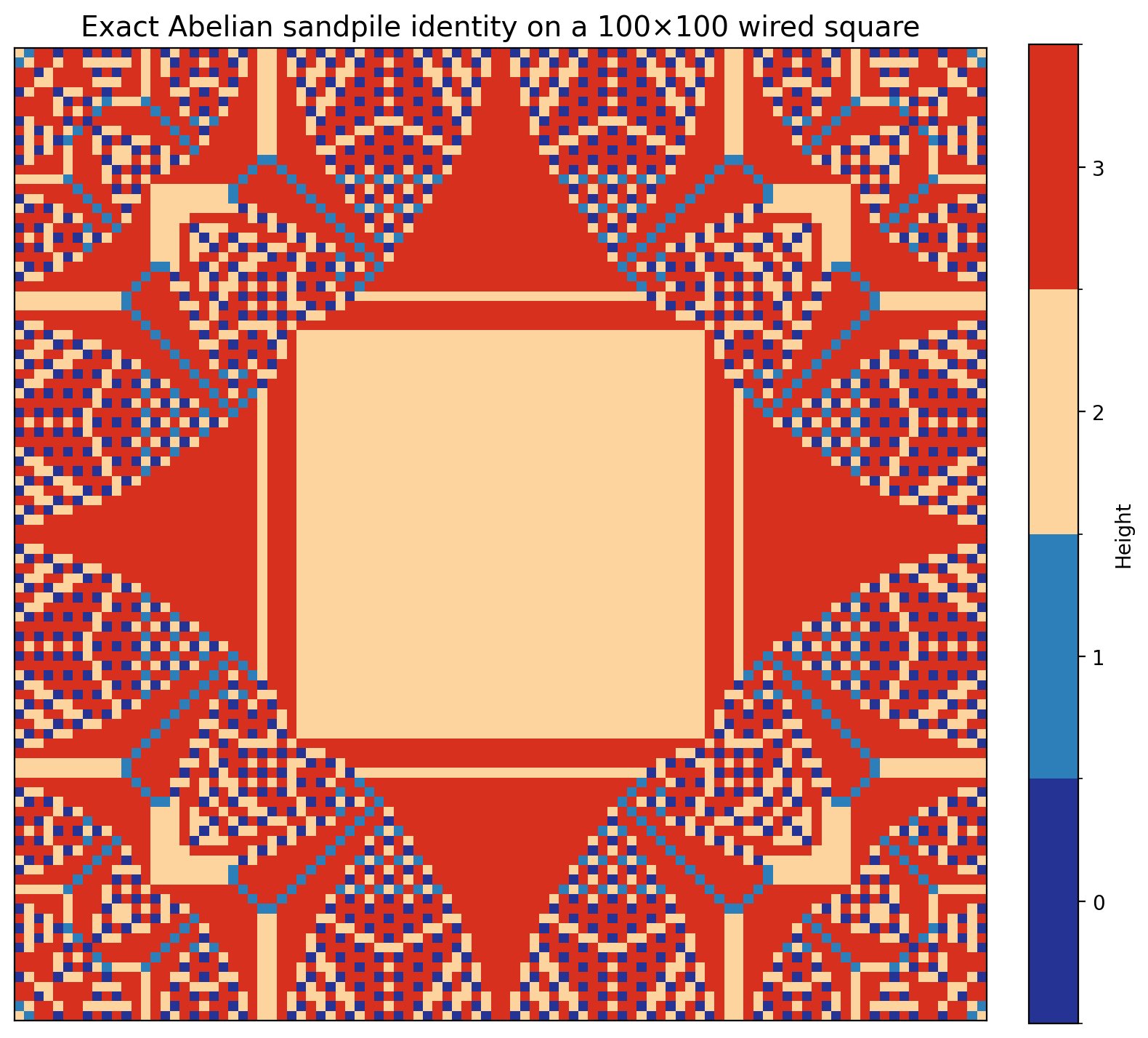}
    \hfill
    \includegraphics[width=0.32\textwidth]{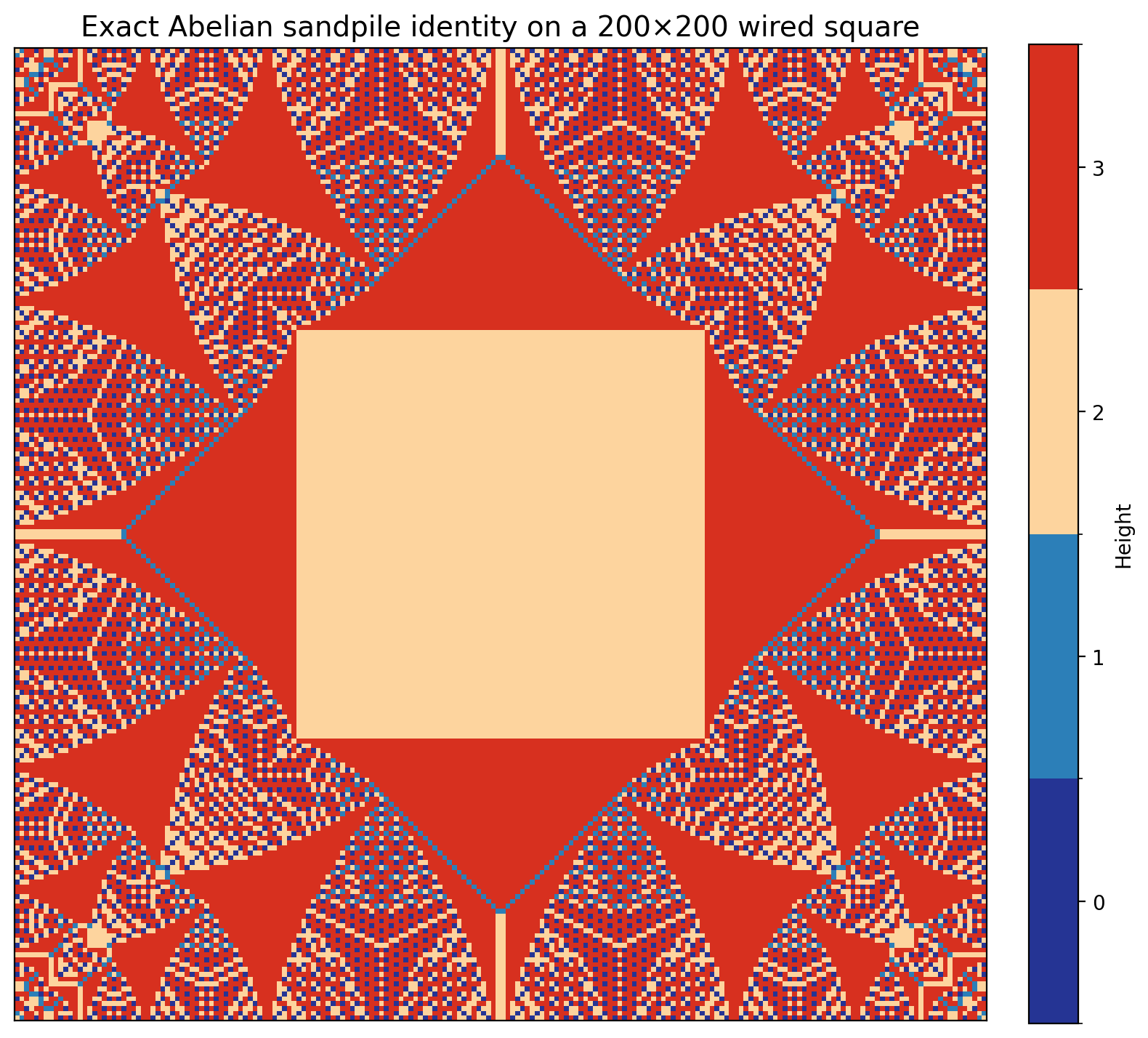}
    \hfill
    \includegraphics[width=0.32\textwidth]{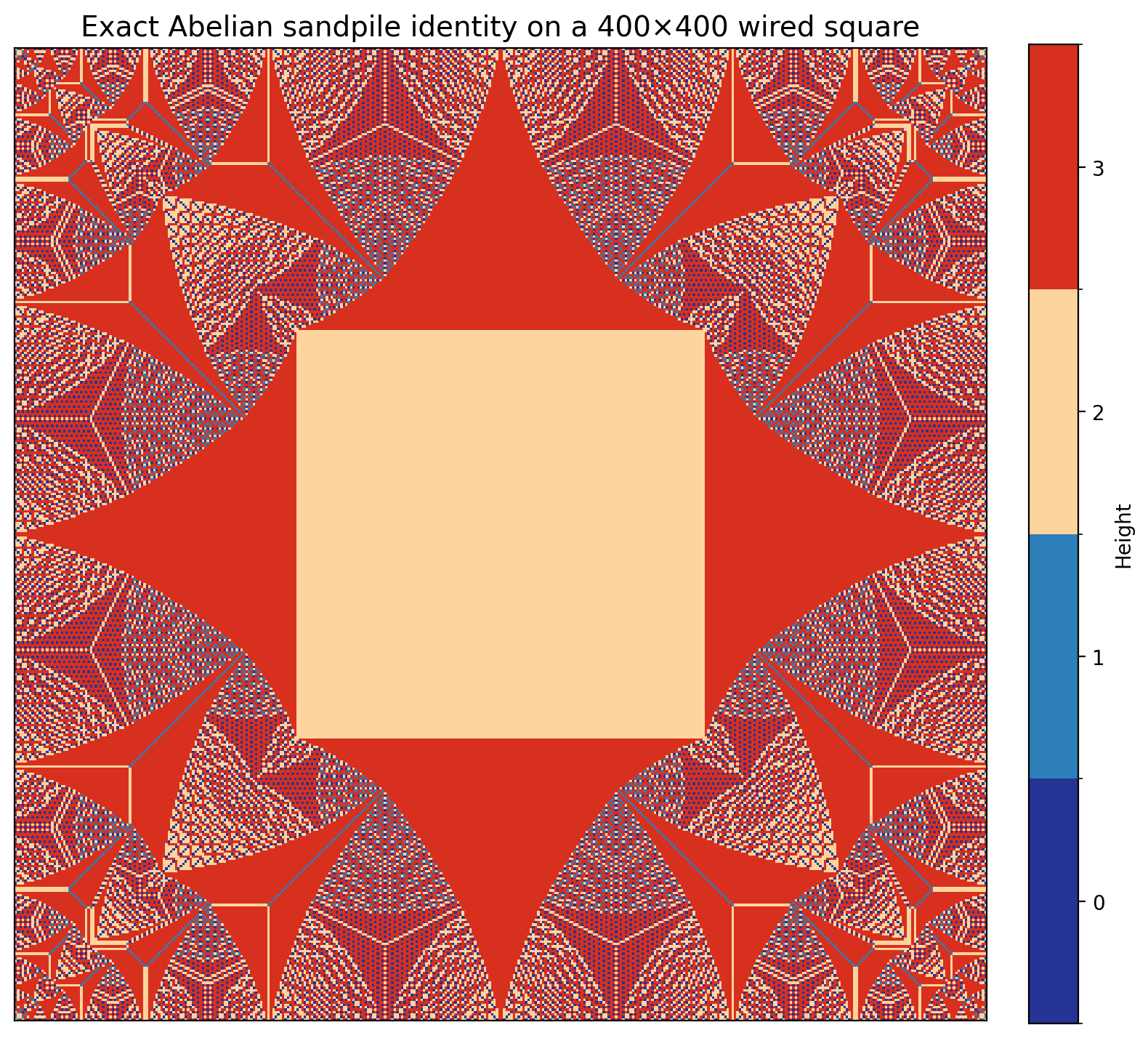}
    \caption{The identity configurations of the abelian sandpile
    on square domains of side lengths $100$, $200$ and $400$,
    respectively, with wired boundary conditions.
    In all three configurations, the central square of
    constant height two is clearly visible.}
    \label{fig:identity}
\end{figure}

\textbf{Outline.}
In Section \ref{sec:prelim}, we recall the necessary background on
abelian sandpiles and establish an integer comparison
principle. In Section \ref{sec:geom}, we derive geometric inequalities
for the corrected potential, which allow us to characterize
its central constant region in terms of its values along
the axes and diagonals. In Section \ref{sec:quad}, we exploit the
burning criterion to establish a quadratic lower bound
on the growth of the corrected potential beyond this
region. Section \ref{sec:cont} is devoted to the continuum obstruction,
which shows that such quadratic growth cannot occur
arbitrarily close to the center of the rescaled domain.
Finally, in Section \ref{sec:main}, we combine these results to prove
Theorem \ref{thm:main}.

\subsection{Related work}

The geometric structure of the sandpile identity on square
domains has been a subject of investigation since the early
work of Dhar et al.~\cite{DRSV1995}, who observed several
remarkable geometric features of the identity configuration.
Among these is the presence of a large central square of
constant height, whose existence was subsequently stated
as an open problem \cite{HLM2008}.
Explicit characterizations of the identity configuration
for other geometries and for a directed variant of the
abelian sandpile model were obtained by \cite{CPS2008}.

A major advance in the understanding of sandpile patterns
was achieved by Pegden and Smart~\cite{PS2013}, who
established the existence of a unique scaling limit for
the single-source abelian sandpile.
Subsequently, \cite{LPS2017}
characterized the nonlinear partial differential equation
governing the scaling limit in two dimensions through the
structure of integer superharmonic matrices.
Building on these results, \cite{PS2020}
developed a theory of pattern stability, allowing one to
upgrade weak convergence to pattern convergence in
certain settings.
For the sandpile identity on elliptical domains,
\cite{Melchionna2022} established that, for
certain ellipses, the proportion of vertices conforming
to a prescribed periodic pattern converges to one.

In 2015, Sportiello~\cite{Sportiello2015} announced an
explicit characterization of the limiting geometry of
the identity configuration on square domains.
However, to the best of our knowledge, no proof of the
existence of a macroscopic central square of exactly
constant height has appeared in the literature.

The structure of the sandpile identity has also been studied
on fractal graphs, most notably on finite approximations of
the Sierpi\'nski gasket. \cite{KSW2024} obtained an explicit recursive
characterization of the identity configuration under
normal boundary conditions. Subsequently, \cite{KS2026} established weak* convergence
of suitably extended identity configurations to a
constant function on the gasket. While this notion of
convergence loses the underlying geometric structure, \cite{KSU2027}
recovered finer geometric information by studying
the convolution of the identity configuration with
the Green's function. In particular, they showed that
the second-order scaling limit is proportional to the
shortest path distance to the nearest corner of the
Sierpi\'nski gasket.

We emphasize that Theorem \ref{thm:main} concerns the exact
microscopic structure of the identity configuration,
rather than its behavior in a weak scaling limit.
In particular, our result excludes even individual
defects within a macroscopic central square.
Our approach relies on recurrence, integrality and
the symmetries of the square, together with classical
potential theory, and does not require an identification
of the continuum scaling limit.

\section{Preliminaries}\label{sec:prelim}

In this section, we recall the algebraic structure of the
abelian sandpile model and establish an integer comparison
principle that will be used repeatedly throughout the proof.
We then introduce the potential associated with the identity
configuration and derive elementary bounds on this potential.

\subsection{The abelian sandpile model}

Let $D \subseteq \mathbb{Z}^2$ be a finite nonempty set.
We impose wired boundary conditions, meaning that all vertices
outside $D$ are identified with a single sink. Throughout,
we write $x \sim y$ whenever $x$ and $y$ are nearest neighbors
in $\mathbb{Z}^2$.

A sandpile configuration is a function
$\eta \colon D \to \mathbb{N}_0$, and we call a configuration
stable if $\eta(x) \leq 3$ for all $x \in D$.
An unstable vertex may topple by sending one particle to each
of its four neighbors, where particles reaching the sink
are removed from the system. Every configuration can be
stabilized by performing legal topplings, and the resulting
stable configuration, denoted by $\eta^\circ$, is independent
of the order in which the topplings are performed.

A stable configuration $\eta$ is called recurrent if, for
every stable configuration $\xi$, there exists a configuration
$\zeta$ such that $(\xi+\zeta)^\circ=\eta$.
The set $\mathcal{R}_D$ of recurrent configurations on $D$
forms a finite abelian group under the operation
\[
    \eta \oplus \xi := (\eta+\xi)^\circ.
\]

For a function $f \colon \mathbb{Z}^2 \to \mathbb{R}$,
we define the discrete Laplacian by
\[
    \Delta f(x)
    := \sum_{y \sim x} \bigl(f(y)-f(x)\bigr).
\]
We denote by $\Delta_D$ the restriction of this operator
to functions on $D$, extended by zero outside $D$.
The sandpile group admits the algebraic characterization
\[
    \mathcal{R}_D
    \cong
    \mathbb{Z}^D/\Delta_D\mathbb{Z}^D,
\]
where the isomorphism maps each recurrent configuration
to its equivalence class in the quotient group.
We refer to \cite{survey} for a detailed account of these facts. A second fundamental characterization of recurrent
configurations is provided by the burning criterion.
For a set $F \subseteq D$, write
\[
    \deg_F(x)
    := \bigl|\{y \in F : y \sim x\}\bigr|.
\]
A nonempty set $F \subseteq D$ is called a forbidden
subconfiguration for $\eta$ if
\[
    \eta(x)<\deg_F(x)
    \qquad \text{for all } x \in F.
\]
The burning criterion states that a stable configuration
is recurrent if and only if it admits no forbidden
subconfiguration.

\subsection{Comparison principle}

We now exploit the burning criterion to derive a comparison
principle for integer-valued functions. In contrast to the
classical comparison principle, we do not require a pointwise
ordering of their Laplacians. Instead, recurrence and
integrality provide the necessary additional structure.

For a finite set $D \subseteq \mathbb{Z}^2$, we denote its
outer vertex boundary by
\[
    \partial D
    := \{y \notin D : y \sim x
        \text{ for some } x \in D\}.
\]

\begin{lemma}
\label{lem:comparison}
Let $D \subseteq \mathbb{Z}^2$ be finite and let
$f,g \colon D \cup \partial D \to \mathbb{Z}$ be such that
$\Delta f \in \mathcal{R}_D$ and
\[
    \Delta g(x) \leq 3
    \qquad \text{for all } x \in D.
\]
If $f \leq g$ on $\partial D$, then $f \leq g$ on $D$.
\end{lemma}

\begin{proof}
Suppose, to obtain a contradiction, that $M := \max_{x \in D} \bigl(f(x)-g(x)\bigr)>0,$
and let $F := \{x \in D : f(x)-g(x)=M\}.$
Since $f-g$ is integer-valued and nonpositive on
$\partial D$, we have
\[
    f(y)-g(y) \leq M-1
\]
for every $y \in (D \cup \partial D)\setminus F$.
Consequently, for every $x \in F$,
\begin{align*}
    \Delta(f-g)(x)
    &=
    \sum_{y\sim x}
    \bigl(f(y)-g(y)-M\bigr) 
    \leq -\bigl(4-\deg_F(x)\bigr).
\end{align*}
Using the assumption on $\Delta g$, we deduce that
\[
    \Delta f(x)
    \leq \Delta g(x)-4+\deg_F(x)
    \leq \deg_F(x)-1.
\]
Thus $F$ is a forbidden subconfiguration for $\Delta f$,
contradicting its recurrence.
\end{proof}

\subsection{The identity potential}

We now specialize to the square domain
$Q_m=\{-m,\ldots,m-1\}^2$.
Recall that $e_m$ denotes the identity element of
$\mathcal{R}_{Q_m}$. By the algebraic characterization
of the sandpile group, the identity configuration
belongs to $\Delta_{Q_m}\mathbb{Z}^{Q_m}$.
Hence there exists an integer-valued function
$u_m \colon \mathbb{Z}^2 \to \mathbb{Z}$ satisfying
\begin{equation}
\label{eq:identity-potential}
    \begin{cases}
        \Delta u_m(x)=e_m(x), & x \in Q_m,\\
        u_m(x)=0, & x \notin Q_m.
    \end{cases}
\end{equation}
Uniqueness of $u_m$ follows from the classical maximum
principle. Moreover, by uniqueness of the identity
configuration and of the solution to
\eqref{eq:identity-potential}, both $e_m$ and $u_m$
inherit all symmetries of $Q_m$. The square $Q_m$ is centered at $(-1/2,-1/2)$.
Its symmetries include the reflections
$(i,j)\mapsto(-i-1,j)$ and $(i,j)\mapsto(i,-j-1)$,
as well as interchange of the coordinates.

Since we are interested in regions of height two,
we introduce the integer-valued quadratic function
\[
    q(i,j)
    := \frac{i(i+1)}{2}+\frac{j(j+1)}{2}.
\]
Observe that $q$ inherits the symmetries of $Q_m$ and
satisfies $\Delta q=2$ throughout $\mathbb{Z}^2$.
We define the corrected potential by
\[
    h_m := u_m-q.
\]
In particular,
\begin{equation*}
\label{eq:corrected-potential}
    \Delta h_m=e_m-2
    \qquad \text{on } Q_m.
\end{equation*}
By stability of $e_m$, we therefore have
\begin{equation*}
\label{eq:laplacian-bounds}
    -2 \leq \Delta h_m \leq 1
    \qquad \text{on } Q_m.
\end{equation*}

The advantage of introducing $h_m$ is that the existence
of a region of constant height two can be established by
showing that $h_m$ is harmonic on that region.
In fact, we will prove the stronger statement that $h_m$
is constant throughout a macroscopic central square.

We conclude this section with an elementary bound on
the potentials, which will later allow us to pass to
a continuum limit.

\begin{lemma}
\label{lem:potential-bound}
There exists a constant $C>0$ such that, for every
$m \in \mathbb{N}$,
\[
    -Cm^2 \leq u_m(x) \leq 0
    \qquad \text{for all } x \in Q_m.
\]
In particular,
\[
    \max_{x\in Q_m}|h_m(x)-h_m(0,0)|
    \leq Cm^2,
\]
after possibly increasing $C$.
\end{lemma}

\begin{proof}
Since $\Delta u_m=e_m\geq 0$ on $Q_m$ and $u_m=0$
on $\partial Q_m$, the maximum principle yields $u_m\leq 0$. For the lower bound, consider the quadratic function
\[
    b_m(i,j):=\frac{3}{2}(i+m+1)(i-m).
\]
Then $\Delta b_m=3$ and $b_m\leq 0$ on
$Q_m\cup\partial Q_m$. Consequently,
\[
    \Delta(u_m-b_m)=e_m-3\leq 0
    \qquad \text{on } Q_m,
\]
and $u_m-b_m\geq 0$ on $\partial Q_m$.
Another application of the maximum principle yields
$u_m\geq b_m$ on $Q_m$.
Since $\max_{x\in Q_m}|b_m(x)|\leq Cm^2$,
this proves the first assertion. The second assertion follows immediately from
$h_m=u_m-q$ and the quadratic growth of $q$.
\end{proof}

\section{Geometric properties of the corrected potential}\label{sec:geom}

The aim of this section is to establish several geometric
inequalities for the corrected potential $h_m$. More
precisely, we will show that its values on each concentric
square are bounded from above by its values along the
central axes and from below by its values along the
diagonals. Furthermore, the values along the axes are
nondecreasing, while those along the diagonals are
nonincreasing.

Throughout this section, we fix $m$ and suppress the
dependence on $m$ in our notation, writing $e=e_m$,
$u=u_m$ and $h=h_m$. Recall that
\[
    e=2+\Delta h
\]
on $Q_m$. By symmetry, it suffices to study the potential
in the triangular region
\[
    \{(i,j)\in Q_m:0\leq j\leq i\}.
\]

\subsection{Boundary estimates and angular monotonicity}

We first establish two estimates, one at the center and
one at the boundary of the domain. These will provide
the boundary conditions needed in the proof of angular
monotonicity.

\begin{lemma}
\label{lem:central-equality}
We have
\[
    h(1,0)=h(0,0).
\]
\end{lemma}

\begin{proof}
By reflection symmetry and symmetry under interchange
of the coordinates, we have
\[
    \Delta h(0,0)
    =2\bigl(h(1,0)-h(0,0)\bigr).
\]
Since $h$ is integer-valued and $-2\leq\Delta h\leq1$,
we must have $\Delta h(0,0)\in\{-2,0\}$.
Equivalently, $e(0,0)\in\{0,2\}$. Suppose that $e(0,0)=0$. By symmetry, the configuration
then vanishes on the four central vertices $F=\{-1,0\}^2.$
Since $\deg_F(x)=2$ for every $x\in F$, this would be a
forbidden subconfiguration, contradicting recurrence
of $e$. Consequently, $e(0,0)=2$, and hence
$\Delta h(0,0)=0$, which proves the assertion.
\end{proof}

The following lemma provides a lower bound on the
absolute value of the potential along the boundary.
Its proof relies on the integer comparison principle
applied to a suitable quadratic function on a smaller
square.

\begin{lemma}
\label{lem:boundary-estimate}
For every $0\leq j\leq m-1$, we have
\[
    -u(m-1,j)\geq m-j.
\]
\end{lemma}

\begin{proof}
Fix $0\leq j\leq m-1$ and put $L=m-j$. Consider the
square
\[
    S=(j,j)+Q_L
      =\{m-2L,\ldots,m-1\}^2.
\]
Observe that $S\subseteq Q_m$ and that $(m-1,j)$
is one of the two central vertices of its rightmost
column. Define the integer-valued function
\[
    v(x)=q(x-(j,j))-\frac{L(L+1)}{2}.
\]
Since $\Delta q=2$, we have $\Delta v=2$ on $S$. Moreover,
for every $x \in \partial S$, we have
$x-(j,j) \in \partial Q_L$. Hence at least one
coordinate of $x-(j,j)$ equals either $-L-1$ or $L$.
By the definition of $q$, it follows that
\[
    q(x-(j,j)) \geq \frac{L(L+1)}{2}.
\]
Consequently, $v \geq 0$ on $\partial S$. Since $u\leq0$ everywhere, we obtain $u\leq v$
on $\partial S$. Furthermore, the restriction
of $e$ to $S$ is recurrent, as any forbidden
subconfiguration for this restriction would also
be a forbidden subconfiguration for $e$. We may therefore apply the integer comparison from Lemma \ref{lem:comparison} to conclude that $u\leq v$ on $S$.
In particular,
\[
    u(m-1,j)
    \leq v(m-1,j)
    =\frac{L(L-1)}{2}-\frac{L(L+1)}{2}
    =-L.
\]
Since $L=m-j$, this proves the assertion.
\end{proof}

We are now in a position to establish our first geometric
inequality for $h$. It states that moving away from the
diagonal while keeping the sum of the two coordinates
fixed cannot decrease the corrected potential.

\begin{proposition}[Angular monotonicity]
\label{prop:angular-monotonicity}
For every $0\leq j\leq i\leq m-1$, we have
\[
    h(i+1,j-1)\geq h(i,j).
\]
In particular,
\[
    h(i+1,0)\geq h(i,0)
    \qquad\text{for }0\leq i\leq m-1.
\]
\end{proposition}

\begin{proof}
Define
\[
    k(i,j):=h(i+1,j-1)-h(i,j).
\]
Our aim is to show that $k\geq0$ on the triangular
region $T=\{(i,j):0\leq j\leq i\leq m-1\}.$ We first examine the boundary values of $k$.
By symmetry under interchange of the coordinates,
\[
    k(i,i+1)=0.
\]
Furthermore, since $u(m,j-1)=0$, we have
\[
    k(m-1,j)=-u(m-1,j)-m+j.
\]
Lemma~\ref{lem:boundary-estimate} therefore implies
that $k(m-1,j)\geq0.$ 
Finally, by reflection symmetry and
Lemma~\ref{lem:central-equality},
\[
    k(0,0)=h(1,0)-h(0,0)=0.
\]

Suppose now, to obtain a contradiction, that
\[
    M:=\min_{(i,j)\in T}k(i,j)<0.
\]
Let $F^+:=\{(i,j)\in T:k(i,j)=M\}$
and define its reflection across the horizontal
central axis by $F^-:=\{(i,-j-1):(i,j)\in F^+\}.$
Set $F=F^+\cup F^-$. We will show that $F$ is a
forbidden subconfiguration for $e$. First consider a vertex $x=(i,j)\in F^+$ with $j\geq1$.
Every neighbor of $x$ either belongs to $T$ or lies
on the boundary where we have already established
nonnegativity of $k$. By integrality and minimality
of $M$, it follows that
\[
    \Delta k(x)\geq4-\deg_F(x).
\]
On the other hand,
\[
    \Delta k(i,j)
    =\Delta h(i+1,j-1)-\Delta h(i,j).
\]
Since $k(m-1,j)\geq0$, we have $i\leq m-2$,
so $(i+1,j-1)\in Q_m$. Stability thus implies
$\Delta h(i+1,j-1)\leq1$, and consequently
\[
    \Delta h(x)\leq\deg_F(x)-3.
\]
Recalling that $e=2+\Delta h$, we obtain $e(x)\leq\deg_F(x)-1$. It remains to consider vertices of $F^+$ on the
central axis. Let $(i,0)\in F^+$ and define
\[
    a_i:=h(i+1,0)-h(i,0),\qquad
    b_i:=h(i,1)-h(i,0).
\]
By reflection symmetry, we have
\[
    k(i,0)=a_i=M,
    \qquad
    k(i,1)=a_i-b_i.
\]
Moreover, reflection symmetry gives
\[
    \Delta h(i,0)=a_i-a_{i-1}+b_i.
\]
Substituting the preceding identities, we obtain
\[
    e(i,0)
    =2-(a_{i-1}-M)-(k(i,1)-M).
\]
Both terms being subtracted are nonnegative by
minimality of $M$. Let $I_L$ and $I_U$ denote the indicators that
$(i-1,0)$ and $(i,1)$, respectively, belong to $F$.
By integrality,
\[
    a_{i-1}-M\geq1-I_L,
    \qquad
    k(i,1)-M\geq1-I_U.
\]
It follows that
\[
    e(i,0)\leq I_L+I_U.
\]
By construction of $F$, the reflected vertex
$(i,-1)$ also belongs to $F$, and hence
\[
    \deg_F(i,0)\geq1+I_L+I_U.
\]
Consequently,
\[
    e(i,0)\leq\deg_F(i,0)-1.
\]
Notice that $i=0$ is excluded by $k(0,0)=0$, which cannot be the minimal value $M<0$. By reflection symmetry, the same inequalities hold
on $F^-$. We have thus shown that
\[
    e(x)<\deg_F(x)
    \qquad\text{for every }x\in F.
\]
This contradicts recurrence of $e$. We conclude that $k\geq0$ on $T$, proving the first
assertion. The second assertion follows by taking
$j=0$ and using reflection symmetry.
\end{proof}

\subsection{Diagonal concavity and transverse monotonicity}

Having established angular monotonicity, we now study
the behavior of the corrected potential along the diagonal.
To this end, we introduce the sequences
\[
    B_i:=h(i,i), \qquad C_i:=h(i+1,i),
    \qquad 0\leq i\leq m-1.
\]
We will show that the interlaced sequence of these
potential values is concave. This will subsequently
provide the boundary conditions needed to establish
monotonicity in the transverse direction. Recall that a sequence $(a_n)_{n=0}^N$ is called
concave if
\[
    2a_n \geq a_{n-1}+a_{n+1}
\]
for every $1\leq n\leq N-1$, or equivalently,
if its successive increments are nonincreasing.

\begin{proposition}
\label{prop:diagonal-concavity}
The sequence
\[
    B_0,C_0,B_1,C_1,\ldots,B_{m-1},C_{m-1}
\]
is concave and nonincreasing.
\end{proposition}

\begin{proof}
We first consider the potential at vertices lying
on the diagonal. By symmetry under interchange
of the coordinates, we have
\[
    \Delta h(i,i)
    =2(C_i+C_{i-1}-2B_i)
\]
for every $1\leq i\leq m-1$. Since $\Delta h\leq1$ on $Q_m$ and $h$ is
integer-valued, it follows that
\begin{equation}
\label{eq:diagonal-concavity}
    2B_i\geq C_i+C_{i-1}.
\end{equation}

Next, we consider the vertices adjacent to the
diagonal. By Proposition \ref{prop:angular-monotonicity}, we have
\[
    h(i+2,i)\geq h(i+1,i+1)=B_{i+1}
\]
and
\[
    h(i+1,i-1)\geq h(i,i)=B_i
\]
for every $0\leq i\leq m-2$. Consequently, expanding the discrete Laplacian
at $(i+1,i)$ yields
\begin{align*}
    \Delta h(i+1,i)
    &=h(i+2,i)+h(i,i)
    +h(i+1,i+1)+h(i+1,i-1)-4C_i
    \\&\geq 2(B_i+B_{i+1}-2C_i).
\end{align*}
Using again the stability bound $\Delta h\leq1$
and integrality of $h$, we deduce that
\begin{equation}
\label{eq:off-diagonal-concavity}
    2C_i\geq B_i+B_{i+1}.
\end{equation}

Together, \eqref{eq:diagonal-concavity} and
\eqref{eq:off-diagonal-concavity} establish
concavity of the interlaced sequence.

Furthermore, by Lemma \ref{lem:central-equality}, we have $B_0=C_0$.
Since the successive increments of a concave
sequence are nonincreasing, and since the first
increment is zero, all subsequent increments
are nonpositive. This proves that the sequence
is nonincreasing.
\end{proof}

The preceding proposition provides the necessary control
of the corrected potential along the diagonal. We now use
this information to establish monotonicity in the transverse
direction by applying the integer comparison principle
from Lemma \ref{lem:comparison} to a suitable translation of the potential.

\begin{proposition}[Transverse monotonicity]
\label{prop:transverse-monotonicity}
For every $1\leq j\leq i\leq m-1$, we have
\[
    h(i,j-1)\geq h(i,j).
\]
In particular, for every $0\leq j\leq i\leq m-1$,
\[
    h(i,i)\leq h(i,j)\leq h(i,0).
\]
\end{proposition}

\begin{proof}
Consider the triangular domain
\[
    D:=\{(i,j):1\leq j\leq i\leq m-1\},
\]
and define
\[
    \ell(i,j):=h(i,j-1)-h(i,j).
\]
Our aim is to show that $\ell\geq0$ on $D$.
We first establish this inequality on the outer vertex
boundary of $D$. By reflection symmetry, we have
\[
    \ell(i,0)=h(i,-1)-h(i,0)=0
\]
for every $1\leq i\leq m-1$. Furthermore, by symmetry under interchange of the
coordinates and Proposition \ref{prop:diagonal-concavity}, we have
\[
    \ell(i,i+1)
    =h(i,i)-h(i,i+1)
    =B_i-C_i\geq0
\]
for every $0\leq i\leq m-1$. Finally, since $u$ vanishes outside $Q_m$, we have
\[
    \ell(m,j)
    =q(m,j)-q(m,j-1)
    =j\geq0
\]
for every $1\leq j\leq m-1$. Since these three parts exhaust the outer vertex boundary
of $D$, we conclude that $\ell\geq0$ on $\partial D$. To extend this inequality to the interior of $D$, we
introduce the integer-valued functions
\[
    f(i,j):=u(i,j),
    \qquad
    g(i,j):=u(i,j-1)+j.
\]
By the definition of the corrected potential and the
identity $q(i,j)-q(i,j-1)=j$, we have
\[
    g(i,j)-f(i,j)
    =h(i,j-1)-h(i,j)
    =\ell(i,j).
\]
Consequently, $f\leq g$ on $\partial D$. Moreover, $\Delta f$ is recurrent on $D$, being the
restriction of the recurrent configuration $e$ to $D$.
Since the function $(i,j)\mapsto j$ is harmonic, we also
have
\[
    \Delta g(i,j)
    =\Delta u(i,j-1)
    =e(i,j-1)\leq3
\]
for every $(i,j)\in D$. We may therefore apply Lemma \ref{lem:comparison} to conclude that
$f\leq g$ throughout $D$. Equivalently, $\ell\geq0$
throughout $D$, proving the first assertion. The second assertion follows by iterating the first
inequality.
\end{proof}

\subsection{The central constant region}

We now combine the geometric inequalities established
in the preceding subsections. In particular, they allow
us to characterize the central region on which the
corrected potential is constant in terms of its values
along the central axes and the diagonals.

Recall that $B_i=h(i,i)$, and define
\[
    A_i:=h(i,0), \qquad 0\leq i\leq m-1.
\]
By Proposition \ref{prop:angular-monotonicity}, the sequence $(A_i)_i$ is
nondecreasing, while Proposition \ref{prop:diagonal-concavity} implies that
$(B_i)_i$ is nonincreasing. Moreover, Proposition \ref{prop:transverse-monotonicity}
yields
\begin{equation}
\label{eq:geometric-ordering}
    B_i\leq h(i,j)\leq A_i
\end{equation}
for every $0\leq j\leq i\leq m-1$. In particular, the difference
\[
    G_i:=A_i-B_i
\]
is nonnegative and nondecreasing. As long as this
difference vanishes, the corrected potential must be
constant on the corresponding concentric squares.
We therefore define
\[
    r_m:=
    \min\bigl(
        \{i\in\{0,\ldots,m-1\}:G_i>0\}
        \cup\{m\}
    \bigr).
\]
Note that $r_m\geq1$, since $A_0=B_0=h(0,0)$.

\begin{corollary}
\label{cor:central-constant-region}
The corrected potential $h_m$ is constant on $Q_{r_m}$.
In particular, if $r_m\geq2$, then
\[
    e_m(x)=2
    \qquad\text{for every }x\in Q_{r_m-1}.
\]
Furthermore, if $r_m<m$, then
\[
    G_i>0
    \qquad\text{for every }r_m\leq i\leq m-1.
\]
\end{corollary}

\begin{proof}
By monotonicity of the sequences $(A_i)_i$ and $(B_i)_i$,
we have
\[
    B_i\leq B_0=A_0\leq A_i
\]
for every $0\leq i\leq m-1$. By definition of $r_m$, we have $A_i=B_i$ for every
$i<r_m$. Consequently,
\[
    A_i=B_i=h(0,0)
    \qquad\text{for every }i<r_m.
\]
Together with \eqref{eq:geometric-ordering}, this implies
that
\[
    h(i,j)=h(0,0)
    \qquad\text{for every }0\leq j\leq i<r_m.
\]
By symmetry, $h$ is therefore constant throughout
$Q_{r_m}$.

If $r_m\geq2$, every neighbor of a vertex in
$Q_{r_m-1}$ belongs to $Q_{r_m}$. Hence $\Delta h=0$
on $Q_{r_m-1}$, and the assertion follows from the
identity $e=2+\Delta h$. The final assertion follows immediately from
monotonicity of $(G_i)_i$.
\end{proof}

In view of Corollary \ref{cor:central-constant-region},
in order to establish Theorem \ref{thm:main}, it suffices to prove
that
\begin{equation}
\label{eq:main-reduction}
    \liminf_{m\to\infty}\frac{r_m}{m}>0.
\end{equation}
We have thus reduced the existence of a macroscopic
central square to a lower bound on the index at which
the axis and diagonal values of the corrected potential
first differ. In the following section, we will exploit recurrence
once more to show that, after these two sequences
separate, the corrected potential must exhibit at least
quadratic growth along the central axes.

\section{Quadratic growth beyond the central region}\label{sec:quad}

In the preceding section, we reduced the proof of
Theorem \ref{thm:main} to showing that the first separation index
$r_m$ grows at least linearly in $m$. The aim of this
section is to establish a quantitative lower bound on
the growth of the corrected potential beyond this index.

More precisely, we will show that, once the axis and
diagonal values of the corrected potential separate,
its successive increments along the central axes are
nondecreasing and cannot remain constant for more than
two consecutive steps. Together with integrality,
these properties will imply a quadratic lower bound
on the growth of the corrected potential.

As before, we fix $m$ and suppress its dependence in
our notation. We also write $r=r_m$ and assume that
$r<m$, since otherwise the corrected potential is
constant throughout $Q_m$ by Corollary \ref{cor:central-constant-region}.

Recall that $A_i=h(i,0)$ and $B_i=h(i,i)$.
For $0\leq i\leq m-2$, we define the successive
increments
\[
    a_i:=A_{i+1}-A_i.
\]
By Proposition \ref{prop:angular-monotonicity}, the increments $a_i$ are
nonnegative integers. To exploit recurrence, we consider the sets of
maximizers of the corrected potential along individual
columns. For $r\leq i\leq m-1$, define
\[
    F_i:=
    \{(i,j):-i-1\leq j\leq i,\ h(i,j)=A_i\}.
\]
By \eqref{eq:geometric-ordering} and reflection symmetry, we have
\[
    h(i,j)\leq A_i
    \qquad\text{for every }-i-1\leq j\leq i.
\]
In particular, $F_i$ is nonempty, since it contains
$(i,0)$. Moreover, since $i\geq r$, Corollary \ref{cor:central-constant-region} implies
that $B_i<A_i$. By reflection symmetry,
\[
    h(i,-i-1)=h(i,i)=B_i<A_i.
\]
Consequently,
\begin{equation}
\label{eq:maximizing-column}
    F_i\subseteq
    \{(i,j):-i\leq j\leq i-1\}.
\end{equation}

The exclusion of the two endpoints of the column
will be crucial in the following arguments, since
it allows us to control the neighboring values of
the corrected potential using \eqref{eq:geometric-ordering}.

\begin{lemma}
\label{lem:monotonicity-increments}
For every $r\leq i\leq m-2$, we have
\[
    a_{i-1}\leq a_i.
\]
\end{lemma}

\begin{proof}
Suppose, to obtain a contradiction, that
$a_{i-1}>a_i$ for some $r\leq i\leq m-2$. We introduce the integer-valued function
\[
    g(x,y):=h(x,y)-a_i x.
\]
Since the affine function $(x,y)\mapsto a_i x$
is harmonic, we have
\[
    \Delta g=\Delta h.
\]
In particular,
\[
    e=2+\Delta g
\]
on $Q_m$. By the definition of $a_i$, we have
\[
    g(i+1,0)=g(i,0).
\]
On the other hand, our assumption $a_{i-1}>a_i$
implies that
\[
    g(i,0)-g(i-1,0)
    =a_{i-1}-a_i>0.
\]
Writing $M:=g(i,0)$, we therefore obtain
\begin{equation}
\label{eq:three-column-order}
    g(i-1,0)<M=g(i+1,0).
\end{equation}

Since we have subtracted a function that is constant
along each column, the set $F_i$ consists precisely
of the vertices $(i,j)$, with $-i-1\leq j\leq i$,
at which $g(i,j)=M$. We claim that $F_i$ is a forbidden subconfiguration
for $e$. To see this, fix a vertex $z=(i,j)\in F_i$.
By \eqref{eq:maximizing-column}, we have
$-i\leq j\leq i-1$.

We first consider the two vertical neighbors of $z$.
Since both belong to the column segment
\[
    \{(i,y):-i-1\leq y\leq i\},
\]
their $g$-values are at most $M$. Furthermore,
equality holds precisely when the corresponding
neighbor belongs to $F_i$. Next, since $-i \leq j \leq i-1$, the left neighbor $(i-1,j)$
lies in the column segment $\{(i-1,y):-i \leq y \leq i-1\}.$
Thus, by \eqref{eq:geometric-ordering} and reflection symmetry,
\[
    h(i-1,j)\leq A_{i-1}.
\]
It follows from \eqref{eq:three-column-order} that
\[
    g(i-1,j)\leq g(i-1,0)<M.
\]

Similarly, the right neighbor satisfies
\[
    g(i+1,j)\leq g(i+1,0)=M.
\]

Thus every neighbor of $z$ has $g$-value at most $M$,
and every neighbor outside $F_i$, with the possible
exception of the right neighbor, has $g$-value
strictly smaller than $M$. Since $g$ is integer-valued, each of these strict
inequalities contributes at most $-1$ to the
discrete Laplacian. Consequently,
\[
    \Delta g(z)
    \leq -\bigl(4-\deg_{F_i}(z)-1\bigr)
    =\deg_{F_i}(z)-3.
\]
Recalling that $e=2+\Delta g$, we deduce that
\[
    e(z)\leq\deg_{F_i}(z)-1.
\]
Since this holds for every $z\in F_i$, the nonempty
set $F_i$ is a forbidden subconfiguration for $e$. This contradicts recurrence of $e$ and proves
the assertion.
\end{proof}

The preceding lemma shows that the corrected potential
is convex along the central axes beyond the first
separation index. However, convexity alone does not
imply quadratic growth, since the increments could
remain constant over arbitrarily long intervals.

We therefore strengthen the preceding result by showing
that three consecutive increments cannot coincide.
The proof again relies on the burning criterion, but
this time we consider the union of the maximizing sets
in two neighboring columns.

\begin{lemma}
\label{lem:no-three-equal-increments}
For every $r\leq i\leq m-3$, we have
\[
    a_{i-1}<a_{i+1}.
\]
In particular, three consecutive increments
$a_{i-1},a_i,a_{i+1}$ cannot be equal.
\end{lemma}

\begin{proof}
By Lemma \ref{lem:monotonicity-increments},
\[
    a_{i-1}\leq a_i\leq a_{i+1}.
\]
It therefore suffices to rule out the possibility that
\[
    a_{i-1}=a_i=a_{i+1}=:k.
\]

Suppose that these three increments coincide and define
\[
    g(x,y):=h(x,y)-kx.
\]
As in the proof of the preceding lemma, we have
\[
    e=2+\Delta g
\]
on $Q_m$. Since the three increments coincide, the values of $g$
along the central axis satisfy
\[
    g(i-1,0)=g(i,0)=g(i+1,0)=g(i+2,0).
\]
Denote this common value by $M$. Consider the nonempty set
\[
    F:=F_i\cup F_{i+1},
\]
where $F_i$ and $F_{i+1}$ are the maximizing sets
introduced above. Notice that $g(z)=M$ for every
$z\in F$. We will show that $F$ is a forbidden subconfiguration
for $e$. By \eqref{eq:maximizing-column}, we have
\[
    F_i\subseteq
    \{(i,j):-i\leq j\leq i-1\}
\]
and
\[
    F_{i+1}\subseteq
    \{(i+1,j):-i-1\leq j\leq i\}.
\]

First, consider a vertex $z=(i,j)\in F_i$.
As in the proof of the preceding lemma, both vertical
neighbors have $g$-value at most $M$, with equality
precisely when they belong to $F_i$. Moreover, since $-i\leq j\leq i-1$, the geometric
ordering in \eqref{eq:geometric-ordering} and reflection symmetry yield
\[
    g(i-1,j)\leq g(i-1,0)=M
\]
and
\[
    g(i+1,j)\leq g(i+1,0)=M.
\]
If equality holds in the latter inequality, then
$(i+1,j)\in F_{i+1}$. Consequently, every neighbor of $z$ has $g$-value
at most $M$, and the only neighbor outside $F$
that can have $g$-value equal to $M$ is its
left neighbor. Next, consider a vertex $z=(i+1,j)\in F_{i+1}$.
Since $-i-1\leq j\leq i$, both vertical neighbors
again have $g$-value at most $M$, with equality
precisely when they belong to $F_{i+1}$. Furthermore, the left and right neighbors satisfy
\[
    g(i,j)\leq g(i,0)=M
\]
and
\[
    g(i+2,j)\leq g(i+2,0)=M.
\]
If equality holds in the former inequality, then
$(i,j)\in F_i$. Thus every neighbor of $z$ has $g$-value at most $M$,
and the only neighbor outside $F$ that can have
$g$-value equal to $M$ is its right neighbor. Combining the two cases, we conclude that, for every
$z\in F$, all neighbors of $z$ have $g$-value at
most $M$, and at most one neighbor outside $F$
can have $g$-value equal to $M$.

By integrality, it follows that
\[
    \Delta g(z)\leq
    -\bigl(4-\deg_F(z)-1\bigr)
    =\deg_F(z)-3.
\]
Consequently,
\[
    e(z)=2+\Delta g(z)\leq\deg_F(z)-1
\]
for every $z\in F$. Hence $F$ is a forbidden subconfiguration for $e$,
contradicting recurrence. This proves the assertion.
\end{proof}

We are now in a position to establish the main result
of this section. The preceding two lemmas imply that
the nonnegative integer increments of the corrected
potential must increase by at least one every two
steps. Summing these increments yields the following
quadratic lower bound.

\begin{proposition}[Quadratic growth]
\label{prop:quadratic-growth}
If $r_m<m$, then, for every $r_m\leq j\leq m-1$,
we have
\[
    A_j-A_0
    \geq
    \left\lfloor\frac{(j-r_m)^2}{4}\right\rfloor.
\]
\end{proposition}

\begin{proof}
As before, write $r=r_m$.
By Corollary \ref{cor:central-constant-region}, the corrected potential is constant
on $Q_r$. In particular,
\[
    A_{r-1}=A_0.
\]
Moreover, Proposition \ref{prop:angular-monotonicity} yields $a_{r-1}\geq0$. By Lemma \ref{lem:monotonicity-increments}, we have
\[
    a_{r-1+\ell}\geq a_{r-2+\ell}
\]
for every $1\leq\ell\leq m-r-1$. Furthermore, by Lemma
\ref{lem:no-three-equal-increments}
and integrality of the increments, we have
\[
    a_{r-1+\ell}
    \geq a_{r-3+\ell}+1
\]
for every $2\leq\ell\leq m-r-1$. Combining these inequalities with $a_{r-1}\geq0$,
an elementary induction gives
\[
    a_{r-1+\ell}
    \geq\left\lfloor\frac{\ell}{2}\right\rfloor
\]
for every $0\leq\ell\leq m-r-1$. Consequently, for every $r\leq j\leq m-1$,
\begin{align*}
    A_j-A_0
    =A_j-A_{r-1}
    =\sum_{k=r-1}^{j-1}a_k
    =\sum_{\ell=0}^{j-r}a_{r-1+\ell}
    \geq
    \sum_{\ell=0}^{j-r}
    \left\lfloor\frac{\ell}{2}\right\rfloor
    =\left\lfloor\frac{(j-r)^2}{4}\right\rfloor.
\end{align*}
This proves the assertion.
\end{proof}

Proposition \ref{prop:quadratic-growth} shows that
the separation of the axis and diagonal traces has
a substantial effect on the corrected potential:
once these traces separate, the potential must grow
at least quadratically along the central axes.

In the following section, we will pass to a continuum
limit and show that such growth cannot occur
arbitrarily close to the center of the rescaled square,
given the Laplacian bounds and the geometric
inequalities established in Section \ref{sec:geom}.

\section{The continuum obstruction}\label{sec:cont}

In this section, we pass from the discrete corrected
potentials to a continuum limit. The aim is to show that
the quadratic growth established in Proposition \ref{prop:quadratic-growth} is
incompatible with the Laplacian bounds and symmetries of
the corrected potential if the first separation index
$r_m$ is of smaller order than $m$.

Importantly, we do not need to identify the continuum
limit of the corrected potential. Instead, we will derive
a collection of necessary properties of any subsequential
limit and show that these properties lead to a
contradiction.

\subsection{Compactness of the rescaled potentials}

To distinguish between the discrete and continuous
Laplacians, we write $\Delta_{\mathrm d}$ and
$\Delta_{\mathrm c}$, respectively. Let $\Omega=(-1,1)^2$ and consider the rescaled lattice
\[
    \mathcal L_m
    := \frac{1}{m}
       \left(\mathbb Z^2+\frac12(1,1)\right).
\]
The translation by $\frac12(1,1)$ ensures that the
reflection axes of the rescaled square coincide with
the coordinate axes. For $z\in\mathbb Z^2$, define
\[
    H_m\left(\frac{z+\frac12(1,1)}{m}\right)
    :=\frac{h_m(z)-h_m(0,0)}{m^2}.
\]
We extend $H_m$ to a continuous function on $\mathbb R^2$
by bilinear interpolation between neighboring lattice
vertices. By Lemma \ref{lem:potential-bound}, the sequence $(H_m)_m$ is locally uniformly
bounded on $\Omega$. Moreover, the functions $H_m$ inherit
the reflection and rotation symmetries of the square and
satisfy $H_m(0)=0$.

\begin{proposition}[Compactness]
\label{prop:compactness}
The sequence $(H_m)_m$ is relatively compact in the
topology of local uniform convergence on $\Omega$.
Moreover, every subsequential limit $H$ satisfies
\[
    -2\leq \Delta_{\mathrm c}H\leq1
\]
in the distributional sense, inherits all symmetries
of $\Omega$, and satisfies $H(0)=0$.
\end{proposition}

\begin{proof}
We first establish local equicontinuity of the rescaled
potentials. The main idea is to approximate the corrected
potential locally by a discrete harmonic function.

Fix a compact set $K\subseteq\Omega$ and choose
$\delta>0$ sufficiently small compared with the
distance between $K$ and $\partial\Omega$.
For sufficiently large $m$, put
\[
    R=\lfloor\delta m\rfloor.
\]
Let $z\in\mathbb Z^2$ be such that
$(z+\frac12(1,1))/m\in K$, and consider the lattice box
\[
    D_R(z):=\{w\in\mathbb Z^2:
                    \|w-z\|_\infty\leq R\}.
\]
By our choice of $\delta$, this box and its outer
vertex boundary are contained in $Q_m$ for all
sufficiently large $m$. Write
\[
    f_m:=h_m-h_m(0,0).
\]
Let $v_m$ be the discrete harmonic function on $D_R(z)$
with boundary values $f_m$ on $\partial D_R(z)$.
Then the difference
\[
    p_m:=f_m-v_m
\]
satisfies
\[
    \Delta_{\mathrm d}p_m
    =\Delta_{\mathrm d}h_m
    \qquad\text{on }D_R(z),
\]
and vanishes on $\partial D_R(z)$. Since $-2\leq\Delta_{\mathrm d}h_m\leq1$,
comparison with a quadratic barrier, as in the
proof of Lemma \ref{lem:potential-bound}, yields
\[
    \|p_m\|_\infty\leq CR^2.
\]
Furthermore, by the maximum principle and Lemma \ref{lem:potential-bound},
\[
    \|v_m\|_\infty\leq Cm^2.
\]

We now use the standard interior gradient estimate
for discrete harmonic functions, see
\cite[Theorem 6.3.8]{LawlerLimic}.
It yields
\[
    |v_m(w')-v_m(w)|
    \leq \frac{C}{R}\|v_m\|_\infty
    \leq \frac{Cm^2}{R}
\]
whenever $w,w'$ are neighboring vertices contained
in the inner half of $D_R(z)$. Summing this estimate along a nearest-neighbor path,
we obtain
\[
    |v_m(w)-v_m(z)|
    \leq \frac{Cm^2}{R}\|w-z\|_1
\]
for every $w\in D_{\lfloor R/2\rfloor}(z)$. Combining this estimate with the bound on $p_m$ yields
\[
    |f_m(w)-f_m(z)|
    \leq
    C\left(
        R^2+\frac{m^2}{R}\|w-z\|_1
    \right).
\]
After dividing by $m^2$ and passing to the rescaled
coordinates, we obtain
\[
    |H_m(x)-H_m(y)|
    \leq C\left(
        \delta^2+\frac{|x-y|}{\delta}
    \right)
\]
for sufficiently close rescaled lattice vertices
$x,y\in K$. By bilinear interpolation, the same estimate holds
for arbitrary sufficiently close points of $K$,
up to an additional term of order $(m\delta)^{-1}$.

Choosing first $\delta$ sufficiently small and
subsequently $|x-y|$ sufficiently small establishes
local equicontinuity. Together with the local uniform
boundedness, the Arzel\`a-Ascoli theorem and a diagonal
subsequence argument imply relative compactness in
the topology of local uniform convergence.

It remains to establish the Laplacian bounds for
any subsequential limit. Suppose, along a subsequence,
that $H_m$ converges locally uniformly to $H$. For a function $\varphi$ on $\mathbb R^2$, define
the rescaled discrete Laplacian by
\[
    \Delta_m\varphi(x)
    :=m^2\sum_{k=1}^2
    \left(
        \varphi(x+m^{-1}e_k)
        +\varphi(x-m^{-1}e_k)
        -2\varphi(x)
    \right),
\]
where $e_1,e_2$ denote the standard coordinate vectors. By the definition of $H_m$, we have
\[
    -2\leq\Delta_m H_m(x)\leq1
\]
at rescaled lattice vertices corresponding to $Q_m$. Let $\varphi\in C_c^\infty(\Omega)$ be nonnegative.
Discrete summation by parts gives
\[
    \frac1{m^2}\sum_{x\in\mathcal L_m}
        H_m(x)\Delta_m\varphi(x)
    =
    \frac1{m^2}\sum_{x\in\mathcal L_m}
        \varphi(x)\Delta_m H_m(x).
\]
For all sufficiently large $m$, the support of
$\varphi$ lies in the rescaled domain. Consequently,
\[
    -\frac2{m^2}\sum_{x\in\mathcal L_m}\varphi(x)
    \leq
    \frac1{m^2}\sum_{x\in\mathcal L_m}
        H_m(x)\Delta_m\varphi(x)
    \leq
    \frac1{m^2}\sum_{x\in\mathcal L_m}\varphi(x).
\]

Since $\Delta_m\varphi$ converges uniformly to
$\Delta_{\mathrm c}\varphi$, local uniform convergence
and convergence of the corresponding Riemann sums
yield
\[
    -2\int_\Omega\varphi(x)\,dx
    \leq
    \int_\Omega H(x)\Delta_{\mathrm c}\varphi(x)\,dx
    \leq
    \int_\Omega\varphi(x)\,dx.
\]
This proves the claimed distributional Laplacian
bounds. Finally, the symmetries of $H_m$ and the equality
$H_m(0)=0$ are preserved under local uniform convergence.
\end{proof}

\subsection{A continuum rigidity result}

We now establish the analytic result that will ultimately
lead to a contradiction. The idea is to exploit the
symmetries of the limiting potential to construct a
homogeneous function of degree two satisfying the same
Laplacian and growth inequalities. The homogeneity then allows us to reduce the problem
to an ordinary differential inequality for the angular
component of the function.

We first establish a quadratic bound near the origin.
Although a bounded Laplacian does not generally imply
such a bound, the additional rotational symmetry rules
out the lower-order harmonic terms that could otherwise
prevent quadratic growth.

\begin{lemma}
\label{lem:quadratic-bound-continuum}
Let $H$ be a continuous function on the open unit disk
$B_1(0)\subseteq\mathbb R^2$ satisfying $H(0)=0$ and
\[
    -2\leq\Delta_{\mathrm c}H\leq1
\]
in the distributional sense. Suppose further that $H$ is invariant under rotation
by $\pi/2$ around the origin. Then there exists a
constant $C>0$ such that
\[
    |H(x)|\leq C|x|^2
\]
for all $x$ sufficiently close to the origin.
\end{lemma}

\begin{proof}
For $0<R<1$, write
\[
    M(R):=\max_{|x|\leq R}|H(x)|.
\]
Let $v_R$ be the harmonic function on $B_R(0)$ with
boundary values $H$ on $\partial B_R(0)$. Since
\[
    -2\leq\Delta_{\mathrm c}(H-v_R)\leq1
\]
and $H-v_R$ vanishes on $\partial B_R(0)$,
comparison with the quadratic function
\[
    b_R(x):=\frac12(R^2-|x|^2)
\]
yields
\[
    |H(x)-v_R(x)|\leq b_R(x)
\]
for every $x\in B_R(0)$.
In particular,
\[
    \|H-v_R\|_\infty\leq\frac{R^2}{2}.
\]

Moreover, the maximum principle gives
\[
    \|v_R\|_\infty\leq M(R).
\]
By uniqueness of the solution to the harmonic
Dirichlet problem, $v_R$ inherits the rotational
symmetry of $H$.

We now exploit this symmetry. Since $v_R$ is invariant
under rotation by $\pi/2$, its gradient at the origin
vanishes, and its Hessian at the origin is a scalar
multiple of the identity matrix. Since $v_R$ is harmonic,
the trace of this Hessian vanishes, and hence the
Hessian itself vanishes. Furthermore, invariance under rotation by $\pi$
implies that all odd-order derivatives at the origin
vanish. Consequently, the Taylor expansion of $v_R$
around the origin has no nonconstant terms of degree
less than four.

By the standard interior derivative estimates for
harmonic functions and Taylor's theorem, we therefore
obtain
\[
    |v_R(x)-v_R(0)|
    \leq C\left(\frac{|x|}{R}\right)^4 M(R)
\]
for every $|x|\leq R/2$, where $C$ is independent of $R$. Recalling that $H(0)=0$, we deduce that, for every
$0<\rho\leq1/2$,
\begin{align*}
    M(\rho R)
    \leq
    \max_{|x|\leq\rho R}|H(x)-v_R(x)|
    +
    \max_{|x|\leq\rho R}|v_R(x)-v_R(0)|
    +|v_R(0)-H(0)|
    \leq R^2+C\rho^4M(R).
\end{align*}

Fix $\rho>0$ sufficiently small that
$C\rho^2\leq1/2$. Dividing the preceding inequality
by $(\rho R)^2$, we obtain
\[
    \frac{M(\rho R)}{(\rho R)^2}
    \leq
    \frac1{\rho^2}
    +\frac12\frac{M(R)}{R^2}.
\]

Fixing some $R_0\in(0,1)$ and iterating this inequality
along the sequence of radii $(\rho^kR_0)_k$ yields
\[
    \sup_{k\geq0}
    \frac{M(\rho^kR_0)}{(\rho^kR_0)^2}
    <\infty.
\]
Since $M$ is nondecreasing, the same bound, up to a
constant factor, holds for all radii between two
successive elements of this sequence. Consequently, there exists a constant $C'>0$ such that
\[
    M(R)\leq C'R^2
\]
for all sufficiently small $R>0$.
This proves the assertion.
\end{proof}

The preceding lemma ensures that the second-order
rescalings of the limiting potential remain bounded
near the origin. We now construct a homogeneous limit
by averaging over logarithmic scales. The advantage of logarithmic averaging is that a
spatial rescaling corresponds to a translation in the
averaging parameter. In the limit, the effect of such
a translation disappears, yielding a homogeneous
function.

While rotational symmetry alone was sufficient to establish
the quadratic bound in the preceding lemma, we now exploit
the full reflection symmetry of the limiting potential to
derive boundary conditions for its angular component.

\begin{proposition}[Continuum obstruction]
\label{prop:continuum-obstruction}
There does not exist a continuous function $H$ on
$B_1(0)$ satisfying all of the following properties:
\begin{enumerate}
    \item $H(0)=0$, and $H$ is invariant under
    reflections across the coordinate axes and the
    diagonals;
    \item $-2\leq\Delta_{\mathrm c}H\leq1$
    in the distributional sense;
    \item $H(t,0)\geq t^2/4$ for all sufficiently
    small $t>0$;
    \item $H(t,t)\leq0$ for all sufficiently
    small $t>0$.
\end{enumerate}
\end{proposition}

\begin{proof}
Suppose, to obtain a contradiction, that such a
function $H$ exists. The proof is split into three parts. Firstly, we will construct a homogenous function of degree two by logarithmically averaging $H$ and taking a suitable limit. Using this homogenous limit function, we then derive as a second step a differential inequality for its angular part. Finally, we then show that this differential inequality leads to a contradiction.

\medskip
\noindent
\textit{Step 1: Construction of a homogeneous limit.}

By Lemma \ref{lem:quadratic-bound-continuum}, there
exist constants $C>0$ and $R_0>0$ such that
\[
    |H(x)|\leq C|x|^2
\]
for every $x\in B_{R_0}(0)$.
We choose $R_0$ sufficiently small that the axis and
diagonal inequalities also hold in this neighborhood. For $T>0$, define
\[
    V_T(x):=\frac1T\int_0^T
        e^{2s}H(e^{-s}x)\,ds,
    \qquad x\in B_{R_0}(0).
\]
By the quadratic bound on $H$, we have
\[
    |V_T(x)|\leq C|x|^2.
\]
Furthermore, since the quadratic rescaling preserves
the Laplacian bounds, we have
\[
    -2\leq\Delta_{\mathrm c}V_T\leq1
\]
in the distributional sense.

The functions $V_T$ are therefore locally uniformly
bounded and have uniformly bounded Laplacians.
By standard interior elliptic estimates, they are
locally equicontinuous. Alternatively, this follows
by harmonic approximation, exactly as in the proof
of Proposition \ref{prop:compactness}, using the
continuous interior gradient estimate.

Consequently, we may extract a sequence $T_n\to\infty$
along which $V_{T_n}$ converges locally uniformly to
a continuous function $V$. The limiting function inherits the symmetries of $H$
and satisfies
\[
    -2\leq\Delta_{\mathrm c}V\leq1.
\]
Moreover, since the rescalings preserve the axis and
diagonal inequalities, we obtain
\[
    V(t,0)\geq\frac{t^2}{4},
    \qquad
    V(t,t)\leq0
\]
for all sufficiently small $t>0$. We claim that $V$ is homogeneous of degree two.
Indeed, fix $\lambda>0$ and $x$ such that both
$x$ and $\lambda x$ belong to $B_{R_0}(0)$.
By a change of variables, we have
\begin{align*}
    V_T(\lambda x)
    &=\frac1T\int_0^T
        e^{2s}H(e^{-s}\lambda x)\,ds\\
    &=\frac{\lambda^2}{T}
        \int_{-\log\lambda}^{T-\log\lambda}
        e^{2s}H(e^{-s}x)\,ds.
\end{align*}

Comparing the latter expression with
$\lambda^2V_T(x)$, and recalling that
\[
    |e^{2s}H(e^{-s}x)|\leq C|x|^2
\]
throughout the relevant intervals, we obtain
\[
    |V_T(\lambda x)-\lambda^2V_T(x)|
    \leq
    \frac{2C\lambda^2|x|^2|\log\lambda|}{T}.
\]
Passing to the limit along $(T_n)_n$ yields
\[
    V(\lambda x)=\lambda^2V(x),
\]
as claimed.

\medskip
\noindent
\textit{Step 2: Reduction to an angular inequality.}

By homogeneity, there exists a continuous,
$2\pi$-periodic function $g$ such that, in polar
coordinates,
\[
    V(r\cos\theta,r\sin\theta)=r^2g(\theta).
\]
The expression for the Laplacian in polar coordinates
therefore gives
\[
    \Delta_{\mathrm c}V=4g+g''
\]
in the distributional sense away from the origin. In particular, the Laplacian bounds on $V$ imply
\[
    -2\leq g''+4g\leq1
\]
in the distributional sense. Since $g$ is continuous, these inequalities imply
that $g''$ is represented by a bounded function.
In particular, $g$ is continuously differentiable
with Lipschitz continuous derivative. By reflection symmetry across the horizontal axis
and the diagonal, respectively, we have
\[
    g'(0)=g'(\pi/4)=0.
\]
Furthermore, the growth inequalities for $V$ give
\begin{equation}
\label{eq:angular-boundary-values}
    g(0)\geq\frac14,
    \qquad
    g(\pi/4)\leq0.
\end{equation}

It remains to show that these conditions are
incompatible with the differential inequality
\[
    g''+4g\leq1.
\]

\medskip
\noindent
\textit{Step 3: The angular contradiction.}

Multiplying the differential inequality by the
nonnegative function $\sin(2\theta)$ and integrating
over $[0,\pi/4]$, we obtain
\[
    \int_0^{\pi/4}
        (g''(\theta)+4g(\theta))
        \sin(2\theta)\,d\theta
    \leq
    \int_0^{\pi/4}\sin(2\theta)\,d\theta
    =\frac12.
\]

On the other hand, integrating by parts twice and
using the boundary conditions on $g'$ yields
\begin{align*}
    \int_0^{\pi/4}
        (g''(\theta)+4g(\theta))
        \sin(2\theta)\,d\theta
    =
    \left[
        g'(\theta)\sin(2\theta)
        -2g(\theta)\cos(2\theta)
    \right]_0^{\pi/4}
    =2g(0).
\end{align*}
Consequently,
\[
    g(0)\leq\frac14.
\]

Together with \eqref{eq:angular-boundary-values},
this implies that $g(0)=1/4$. In particular, equality
must hold in the integrated differential inequality. Since $\sin(2\theta)>0$ for every
$\theta\in(0,\pi/4)$, we deduce that
\[
    g''+4g=1
\]
almost everywhere on $(0,\pi/4)$. However, the unique solution of this differential
equation with initial conditions
\[
    g(0)=\frac14,\qquad g'(0)=0
\]
is the constant function $g\equiv1/4$. In particular, $g(\pi/4)=1/4$, contradicting
\eqref{eq:angular-boundary-values}.
This proves the assertion.
\end{proof}

\section{Proof of Theorem 1.1}\label{sec:main}

We now combine the discrete growth estimates established
in Sections \ref{sec:geom} and \ref{sec:quad} with the continuum obstruction from
Section \ref{sec:cont} to prove the existence of a macroscopic
central square of constant height.

\begin{proof}[Proof of Theorem 1.1]
By Corollary \ref{cor:central-constant-region}, it suffices to show that
\[
    \liminf_{m\to\infty}\frac{r_m}{m}>0.
\]

Suppose, to obtain a contradiction, that there exists
a subsequence along which
\[
    \frac{r_m}{m}\longrightarrow0.
\]
By Proposition \ref{prop:compactness}, after passing
to a further subsequence, we may assume that the
rescaled corrected potentials $H_m$ converge locally
uniformly on $\Omega$ to a continuous function $H$. Moreover, $H$ inherits the symmetries of the square,
satisfies $H(0)=0$ and
\[
    -2\leq\Delta_{\mathrm c}H\leq1
\]
in the distributional sense. We next derive the axis and diagonal inequalities
required in Proposition
\ref{prop:continuum-obstruction}. Fix $t\in(0,1)$ and put $j_m=\lfloor tm\rfloor$.
Since $r_m/m\to0$, we have
\[
    r_m\leq j_m\leq m-1
\]
for all sufficiently large $m$. By Proposition \ref{prop:quadratic-growth}, we therefore obtain
\[
    h_m(j_m,0)-h_m(0,0)
    \geq
    \left\lfloor\frac{(j_m-r_m)^2}{4}\right\rfloor.
\]
Equivalently,
\[
    H_m\left(
        \frac{j_m+1/2}{m},\frac{1}{2m}
    \right)
    \geq
    \frac1{m^2}
    \left\lfloor\frac{(j_m-r_m)^2}{4}\right\rfloor.
\]
Since $j_m/m\to t$ and $r_m/m\to0$, local uniform
convergence yields
\[
    H(t,0)\geq\frac{t^2}{4}.
\]

On the other hand, by diagonal monotonicity,
established in Proposition \ref{prop:diagonal-concavity}, we have
\[
    h_m(j_m,j_m)\leq h_m(0,0).
\]
Hence
\[
    H_m\left(
        \frac{j_m+1/2}{m},\frac{j_m+1/2}{m}
    \right)\leq0.
\]
Passing to the limit yields
\[
    H(t,t)\leq0.
\]

Consequently, the restriction of $H$ to $B_1(0)$
satisfies all the assumptions of Proposition
\ref{prop:continuum-obstruction}.
This is a contradiction. We conclude that
\[
    \liminf_{m\to\infty}\frac{r_m}{m}>0.
\]
In particular, there exist constants $c\in(0,1)$
and $m_0\in\mathbb N$ such that
\[
    r_m-1\geq\lfloor cm\rfloor
\]
for every $m\geq m_0$. By Corollary \ref{cor:central-constant-region}, it follows that
\[
    e_m(x)=2
    \qquad\text{for every }x\in Q_{\lfloor cm\rfloor}.
\]
This completes the proof.
\end{proof}

\section{Conclusion and open questions}

In this manuscript, we established the existence of a
macroscopic central square of constant height in the
identity configuration of the abelian sandpile on square
domains of even side length. Our proof demonstrates that
the combination of recurrence, integrality and geometric
symmetry can impose strong restrictions on the microscopic
structure of sandpile configurations, even without an
explicit characterization of their scaling limits.

A natural next question concerns the precise asymptotic
size of the central square. Let $L_m$ denote the side
length of the largest concentric square in $Q_m$ on
which the identity configuration has constant height two.
It would be interesting to determine the limit
\[
    \lim_{m\to\infty}\frac{L_m}{2m}
\]
and to identify its value explicitly. The quadratic
growth estimate established in Proposition \ref{prop:quadratic-growth} suggests
that a characterization of the continuum limit of the
identity potential could be useful in addressing this
question. Another natural direction is to investigate the identity
configuration on square domains of odd side length,
where the geometry of the central region differs from
that of the even case.

More generally, it remains an interesting problem to
understand the geometric structure of the patterns
surrounding the central square. In particular, we hope
that the discrete rigidity arguments developed in this
manuscript may provide useful tools for establishing
the existence of other macroscopic periodic patches
and for understanding the geometry of their interfaces.

\section*{Declaration of AI assistance}

The research was directed by the author, who critically
examined, developed and refined the mathematical arguments
presented in this manuscript. ChatGPT (OpenAI) was used
to assist in the exploration of proof strategies, the
development and verification of mathematical arguments,
the literature search, proofreading, and the preparation
of the manuscript. The author takes full responsibility
for the mathematical content, correctness, and final
presentation of this work.

\bibliographystyle{alpha}
\bibliography{lit}

@article {survey,
    AUTHOR = {J\'arai, Antal A.},
     TITLE = {Sandpile models},
   JOURNAL = {Probab. Surv.},
  FJOURNAL = {Probability Surveys},
    VOLUME = {15},
      YEAR = {2018},
     PAGES = {243--306},
      ISSN = {1549-5787},
   MRCLASS = {60K35 (82C24)},
  MRNUMBER = {3857602},
MRREVIEWER = {Daniel\ Boivin},
       DOI = {10.1214/14-PS228},
       URL = {https://doi.org/10.1214/14-PS228},
}

@article{BTW,
  author  = {Bak, Per and Tang, Chao and Wiesenfeld, Kurt},
  title   = {Self-organized criticality: An explanation of the {$1/f$} noise},
  journal = {Physical Review Letters},
  year    = {1987},
  volume  = {59},
  number  = {4},
  pages   = {381--384},
  doi     = {10.1103/PhysRevLett.59.381}
}

@article{Dhar,
  author  = {Dhar, Deepak},
  title   = {Self-organized critical state of sandpile automaton models},
  journal = {Physical Review Letters},
  year    = {1990},
  volume  = {64},
  number  = {14},
  pages   = {1613--1616},
  doi     = {10.1103/PhysRevLett.64.1613}
}

@article{DRSV1995,
  author  = {Dhar, D. and Ruelle, P. and Sen, S. and Verma, D.-N.},
  title   = {Algebraic aspects of {Abelian} sandpile models},
  journal = {Journal of Physics A: Mathematical and General},
  year    = {1995},
  volume  = {28},
  number  = {4},
  pages   = {805--831},
  doi     = {10.1088/0305-4470/28/4/009}
}

@incollection{HLM2008,
  author    = {Holroyd, Alexander E. and Levine, Lionel and M{\'e}sz{\'a}ros, Karola and Peres, Yuval and Propp, James and Wilson, David B.},
  title     = {Chip-firing and rotor-routing on directed graphs},
  booktitle = {In and Out of Equilibrium 2},
  editor    = {Sidoravicius, Vladas and Vares, Maria Eul{\'a}lia},
  series    = {Progress in Probability},
  volume    = {60},
  pages     = {331--364},
  publisher = {Birkh{\"a}user},
  address   = {Basel},
  year      = {2008},
  doi       = {10.1007/978-3-7643-8786-0_17}
}

@article{JLP2019,
  author  = {Jerison, Daniel C. and Levine, Lionel and Pike, John},
  title   = {Mixing time and eigenvalues of the abelian sandpile {Markov} chain},
  journal = {Transactions of the American Mathematical Society},
  year    = {2019},
  volume  = {372},
  pages   = {8307--8345},
  doi     = {10.1090/tran/7585}
}

@article{AJ2004,
  author  = {Athreya, Siva R. and J{\'a}rai, Antal A.},
  title   = {Infinite volume limit for the stationary distribution of {Abelian} sandpile models},
  journal = {Communications in Mathematical Physics},
  year    = {2004},
  volume  = {249},
  number  = {1},
  pages   = {197--213},
  doi     = {10.1007/s00220-004-1080-0}
}

@article{CPS2008,
  author  = {Caracciolo, Sergio and Paoletti, Guglielmo and Sportiello, Andrea},
  title   = {Explicit characterization of the identity configuration in an {Abelian} sandpile model},
  journal = {Journal of Physics A: Mathematical and Theoretical},
  year    = {2008},
  volume  = {41},
  number  = {49},
  pages   = {495003},
  doi     = {10.1088/1751-8113/41/49/495003}
}

@article{PS2013,
  author  = {Pegden, Wesley and Smart, Charles K.},
  title   = {Convergence of the {Abelian} sandpile},
  journal = {Duke Mathematical Journal},
  year    = {2013},
  volume  = {162},
  number  = {4},
  pages   = {627--642},
  doi     = {10.1215/00127094-2079677}
}

@article{LPS2017,
  author  = {Levine, Lionel and Pegden, Wesley and Smart, Charles K.},
  title   = {The {Apollonian} structure of integer superharmonic matrices},
  journal = {Annals of Mathematics},
  year    = {2017},
  volume  = {186},
  number  = {1},
  pages   = {1--67},
  doi     = {10.4007/annals.2017.186.1.1}
}

@article{PS2020,
  author  = {Pegden, Wesley and Smart, Charles K.},
  title   = {Stability of patterns in the {Abelian} sandpile},
  journal = {Annales Henri Poincar{\'e}},
  year    = {2020},
  volume  = {21},
  number  = {4},
  pages   = {1383--1399},
  doi     = {10.1007/s00023-020-00898-1}
}

@article{Melchionna2022,
  author  = {Melchionna, Andrew},
  title   = {The sandpile identity element on an ellipse},
  journal = {Discrete and Continuous Dynamical Systems},
  year    = {2022},
  volume  = {42},
  number  = {8},
  pages   = {3709--3732},
  doi     = {10.3934/dcds.2022029}
}

@misc{Sportiello2015,
  author       = {Sportiello, Andrea},
  title        = {The limit shape of the {Abelian} sandpile identity},
  year         = {2015},
  howpublished = {Conference talk and abstract, Limit Shapes workshop, ICERM, Brown University},
  note         = {April 14, 2015},
  url          = {https://mathinstitutes.org/videos/videos/364}
}

@article{KSW2024,
  author  = {Kaiser, Robin and Sava-Huss, Ecaterina and Wang, Yuwen},
  title   = {Abelian sandpiles on {Sierpi\'nski} gasket graphs},
  journal = {The Electronic Journal of Combinatorics},
  year    = {2024},
  volume  = {31},
  number  = {1},
  pages   = {P1.6},
  doi     = {10.37236/11520}
}

@incollection{KS2026,
  author    = {Kaiser, Robin and Sava-Huss, Ecaterina},
  title     = {Scaling limit of the sandpile identity element on the {Sierpinski} gasket},
  booktitle = {From Classical Analysis to Analysis on Fractals: A Tribute to Robert Strichartz, Volume 2},
  editor    = {Ruiz, P. A. and Hinz, M. and Okoudjou, K. A. and Rogers, L. G. and Teplyaev, A.},
  series    = {Applied and Numerical Harmonic Analysis},
  publisher = {Birkh{\"a}user},
  year      = {2026},
  note      = {Preprint available at arXiv:2308.12183},
  url       = {https://arxiv.org/abs/2308.12183}
}

@article{KSU2027,
  author  = {Kaiser, Robin and Sava-Huss, Ecaterina and {\"U}berbacher, Julia},
  title   = {On the structure of the sandpile identity element on {Sierpi\'nski} gasket graphs},
  journal = {Computational and Applied Mathematics},
  year    = {2027},
  volume  = {46},
  number  = {2},
  pages   = {79},
  note    = {Article 79; published online October 16, 2026},
  doi     = {10.1007/s40314-026-03928-6}
}

@book{LawlerLimic,
  author    = {Lawler, Gregory F. and Limic, Vlada},
  title     = {Random Walk: A Modern Introduction},
  publisher = {Cambridge University Press},
  address   = {Cambridge},
  series    = {Cambridge Studies in Advanced Mathematics},
  volume    = {123},
  year      = {2010},
  doi       = {10.1017/CBO9780511750854}
}

\end{document}